\documentclass[reqno,12pt]{amsart}

\usepackage{amsmath, epsfig, cite,  setspace}
\usepackage{amssymb}
\usepackage{amsfonts}
\usepackage{latexsym}
\usepackage{amsthm}

\allowdisplaybreaks
\numberwithin{equation}{section}
\makeatletter
\renewcommand{\@seccntformat}[1]{{\csname the#1\endcsname}.\hspace{.5em}}
\makeatother

\newtheorem{thm}{Theorem}[section]

\newtheorem{cor}[thm]{Corollary}
\newtheorem{conj}[thm]{Conjecture}
\newtheorem{lem}[thm]{Lemma}

\numberwithin{equation}{section}

\begin{document}
\title[$q$-Analogues of Van Hamme's (K.2) supercongruence]{$q$-Analogues of Van Hamme's (K.2) supercongruence\\[6pt]and its refinement}

\author{Song-Xiao Li}
\address{College of Mathematics Science, Inner Mongolia Normal University, Huhhot 010022, Inner Mongolia, People's Republic of China}
\email{songxiao\_li@mails.imnu.edu.cn}
\author{Su-Dan Wang}
\address{College of Mathematics Science, Inner Mongolia Normal University, Huhhot 010022, Inner Mongolia, People's Republic of China}
\email{sdwang@imnu.edu.cn}


\date{\today}



\begin{abstract}
We establish a \(q\)-analogue of Van Hamme's (K.2) supercongruence, as well as a $q$-analogue of a related supercongruence proposed by Sun. 
The main feature of our approach is a parameter symmetrization of a basic hypergeometric summation formula due to Wei. 
More precisely, we average four suitable parameter specializations to symmetrize the otherwise asymmetric weight function occurring in the summand. 
The resulting symmetrized identity, together with the creative microscoping method, a \(q\)-WZ argument, 
and the Chinese remainder theorem for coprime polynomials, yields the desired $q$-supercongruences.

\end{abstract}

\maketitle

\section{Introduction}

In his second notebook, Ramanujan recorded a number of rapidly convergent infinite series for \(1/\pi\), one of which is
\begin{align}\label{eq:Rama-K1}
\sum_{k=0}^{\infty}(42k+5)\frac{(\tfrac{1}{2})_k^3}{64^k k!^3}
=\frac{16}{\pi}.
\end{align}
He later included this identity, along with several similar formulas, in \cite{Rama}. These series, now commonly known as Ramanujan-type series, played a central role in the computation of \(\pi\) during the 1980s.
Here and throughout, $(a)_0=1,(a)_n=a(a+1)\cdots(a+n-1)(n\geqslant1)$ denotes the rising factorial.\par
A proof of \eqref{eq:Rama-K1} was not found until 1987 (see \cite{BB}).
In 1997, Van Hamme \cite{Van} formulated \(p\)-adic analogues of several Ramanujan-type series and proposed 13 supercongruence conjectures. One of them, related to \eqref{eq:Rama-K1}, is stated as follows.
\begin{align}\label{eq:Van-k2}
    \text{(K.2)}\hspace{1em}\sum_{k=0}^{(p-1)/2}(42k+5)\frac{(\tfrac{1}{2})^3_k}{64^kk!^3}\equiv 5p(-1)^{(p-1)/2}\pmod{p^4},
\end{align}
where $p$ is an odd prime. 
Among these 13 supercongruences, using properties of certain orthogonal polynomials, Van Hamme\cite{Van} himself proved (C.2), (H.2), and (I.2), as well as a weaker version of (D.2).
The remaining conjectures have subsequently been proved by different methods. For proofs of these conjectures, the reader is referred to\cite{Kilbourn,Long,Long-Rama,McOs,Mortenson,Swisher,Zudilin}.
It is worth noting that (K.2) was the last of Van Hamme's conjectures to be confirmed. In 2016, Osburn and Zudilin \cite{OZ-K2} proved it by means of the WZ method, with a pair of rational functions discovered by Guillera \cite{Guill-pair} playing an essential role in their proof.
Sun\cite[Conjecture~5.1]{Sun} proposed a refinement of \eqref{eq:Van-k2} by conjecturing that 
\begin{align}\label{eq:Sun-HM}
    \sum_{k=0}^{p-1}(42k+5)\frac{(\tfrac{1}{2})^3_k}{64^kk!^3}\equiv 5p(-1)^{(p-1)/2}-p^3E_{p-3}\pmod{p^4}
\end{align}for any prime $p>3$. Here $E_{p-3}$ is the $(p-3)$th Euler number, which may be given by 
\[\sum_{k=0}^{\infty}E_k\frac{x^k}{k!}=\frac{2}{e^x+e^{-x}}.\]
Subsequently, Hu and Mao\cite{Hu-Mao} proved \eqref{eq:Sun-HM} using the same pair of rational functions as that employed by Osburn and Zudilin.

In 2023, applying a basic hypergeometric series identity due to Chu and Zhang\cite{Chu-Zhang}, Wei\cite{Wei} established the following $q$-analogue of \eqref{eq:Rama-K1}.
\begin{align*}
\sum_{k=0}^{\infty}
q^{6k^2}
\frac{(q;q^2)_k^3}{(q^2;q^2)_k^3}
\frac{(1+q^{1+2k})^3(1-q^{1+6k})-q^{1+6k}(1-q^{3+6k})}
{(1-q^3)(1+q)(-q^2;q)^3_{2k}}
=
\frac{(q^3,q^5;q^2)_\infty}{(q^4;q^2)_\infty^2}.
\end{align*} Here and throughout the paper, we let $[n]=(1-q^n)/(1-q)$
denote the {\em$q$-integer}. 
For an integer $n$ and two complex numbers $a$, $q$ with $|q|<1$, define the {\em $q$-shifted factorials} as
\[(a;q)_{\infty}=\prod_{i=0}^{\infty}(1-aq^i),\hspace{1em} (a;q)_n=\frac{(a;q)_{\infty}}{(aq^n;q)_{\infty}}.\]
We also adopt the standard abbreviated notation $(a_1,\dots,a_r;q)_m=(a_1;q)_m\cdots(a_r;q)_m$, where $r\in\mathbb{Z}^+$ and $m\in \mathbb{Z}^+\cup\{0,\infty\} $.
Let $\Phi_n(q)$ be 
the $n$-th {\em cyclotomic polynomial} in $q$, defined by
\[\Phi_n(q)=\prod_{\substack{1\leqslant k \leqslant n\\ \gcd(k,n)=1}}^{}(q-\zeta^k),\]
where $\zeta$ is an $n$-th primitive root of unity. 
The {\em $q$-binomial coefficients} are defined as
$$
{n\brack k}=
\begin{cases}\displaystyle\frac{(q;q)_n}{(q;q)_k (q;q)_{n-k}}, &\text{if $0\leqslant k\leqslant n$,} \\[10pt]
0, &\text{otherwise.}
\end{cases}
$$
For further \(q\)-analogues of Ramanujan-type series, we refer the reader to \cite{KCA}.
Let $A(q)$ and $B(q)$ be two rational functions in $q$ and $P(q)$ a polynomial in $q$ with integer coefficients. We say that $A(q)$ is congruent to $B(q)$ modulo $P(q)$,
denoted by $A(q)\equiv B(q)\pmod{P(q)}$, if $P(q)$ divides the reduced numerator of $A(q)-B(q)$ in $\mathbb{Z}[q]$.

The systematic study of \(q\)-analogues of Van Hamme's supercongruences was initiated by Guo and Zeng \cite{GuoZeng2015}. 
Guo \cite{Guo2018B} first established a \(q\)-analogue of \((\mathrm{B}.2)\) and subsequently treated \((\mathrm{E}.2)\), \((\mathrm{F}.2)\), and \((\mathrm{I}.2)\) \cite{Guo2019EF,Guo2019I}. 
He \cite{Guo2018J,Guo2018L} also proposed complete \(q\)-analogues of \((\mathrm{J}.2)\) and \((\mathrm{L}.2)\), initially proving weaker forms by the \(q\)-WZ method. 
A \(q\)-analogue of \((\mathrm{C}.2)\) was established by Guo and the second author \cite{GuoWang2020} using the $q$-Zeilberger algorithms. 

A major methodological advance was the creative microscoping method introduced by Guo and Zudilin \cite{Guo-Zu-micro}, which has become a principal tool for proving \(q\)-supercongruences modulo high powers of cyclotomic polynomials. 
This method has led to a growing body of elegant results.
In particular, Guo and Zudilin \cite{Guo-Zu-micro} proved the complete \(q\)-analogue of \((\mathrm{L}.2)\), while Guo \cite{Guo2020FourthPower} subsequently established the complete \(q\)-analogue of \((\mathrm{J}.2)\).
Wang and Yue~\cite{WangYue2020A2} and, for the complementary residue class, Guo \cite{Guo2020A2} obtained \(q\)-analogues of \((\mathrm{A}.2)\), 
whereas Liu and Wang obtained direct \(q\)-analogues of \((\mathrm{D}.2)\) and \((\mathrm{G}.2)\), respectively \cite{LiuWang2021D, LiuWang2021G}. 
Moreover, Guo and Zudilin \cite{Guo-Zu-micro} constructed a common \(q\)-analogue of \((\mathrm{B}.2)\) and \((\mathrm{H}.2)\). For \((\mathrm{M}.2)\), Guo \cite{Guo2020Dwork} conjectured a \(q\)-analogue of an equivalent Dwork-type formulation, 
which was subsequently proved in a more general setting by Zudilin \cite{Zudilin2020}. Thus, to the best of our knowledge, except for a direct \(q\)-analogue of \((\mathrm{K}.2)\), all supercongruences on Van Hamme's original list have been treated in the \(q\)-setting.

The main purpose of this paper is to establish a  $q$-analogue of (K.2).
\begin{thm}\label{thm:main-k2}
    Let $n$ be a positive odd integer. Then
\begin{align*}
    &\sum_{k=0}^{(n-1)/2}
q^{6k^2}
\frac{(q;q^2)_k^3}{(q^2;q^2)_k^3(-q^2;q)_{2k}^3}
\frac{(1+q^{1+2k})^3(1-q^{1+6k})-q^{1+6k}(1-q^{3+6k})}
{1-q}\\
&\hspace{1em}\equiv (-1)^{(n-1)/2} q^{(1-n^2)/4}(1+q)^3[n]\\
&\hspace{2em}\times\left\{
\frac{5}{8}
-\frac{(2n-5)(1-q)}{16}[n]
-\frac{(n^2+8n-13)(1-q)^2}{64}[n]^2
\right\} \pmod{[n]\Phi_n(q)^3}.
\end{align*}
\end{thm}
Setting \(n=p^r\) and letting \(q\to1\) in the above result, we obtain the following generalization of the supercongruence \eqref{eq:Van-k2}.
\begin{cor}
For any odd prime $p$ and positive integer $r$, we have
\begin{align*}
    \sum_{k=0}^{(p^r-1)/2}(42k+5)\frac{(\tfrac{1}{2})^3_k}{64^kk!^3}\equiv 5p^r(-1)^{(p^r-1)/2}\pmod{p^{r+3}}.
\end{align*}
\end{cor}
We also obtain the following result, which provides a $q$-analogue of \eqref{eq:Sun-HM}.
\begin{thm}\label{thm:main-k2-2}
Let $n$ be a positive odd integer. Then, modulo $[n]\Phi_n(q)^3$,
\begin{align*}
    &\sum_{k=0}^{n-1}
q^{6k^2}
\frac{(q;q^2)_k^3}{(q^2;q^2)_k^3(-q^2;q)_{2k}^3}
\frac{(1+q^{1+2k})^3(1-q^{1+6k})-q^{1+6k}(1-q^{3+6k})}
{1-q}\\
&\hspace{1em}\equiv (-1)^{(n-1)/2} q^{(1-n^2)/4}(1+q)^3[n]\\
&\hspace{2em}\times\Biggl\{
\frac{5}{8}
-\frac{(2n-5)(1-q)}{16}[n]-\frac{(n^2+8n-13)(1-q)^2}{64}[n]^2\\
&\hspace{2em}
+\frac{q^{(5n^2-9n+4)/2}}{8}[n]^2\sum_{k=1}^{(n-1)/2}\frac{q^{6k(k-1)}((1+q^{2k})^3[6k-2]-q^{6k-2}[6k])}{[2k]^3{2k \brack k}_{q^2}^3}
\Biggr\},
\end{align*}where ${2k\brack k}_{q^2}$ is the $q$-binomial coefficient.
\end{thm}
Note that Sun\cite[Equation~(1.14)]{Sun2} proved that, for a prime $p>3$,
\begin{align*}
    \sum_{k=1}^{(p-1)/2}\frac{21k-8}{k^3\binom{2k}{k}^3}\equiv (-1)^{(p+1)/2}4E_{p-3}\pmod{p}.
\end{align*}
Letting $n=p$ be a prime greater than 3 and taking $q\to1$ in Theorem~\ref{thm:main-k2-2},  we immediately recover $\eqref{eq:Sun-HM}$.

As a consequence of Theorem~\ref{thm:main-k2-2}, upon taking \(n=p^r\) and letting \(q\to1\), we obtain the following corollary.
\begin{cor}\label{cor:sun-gen}
For any odd prime $p$ and positive integer $r$, we have
\begin{align*}
    \sum_{k=0}^{p^r-1}(42k+5)\frac{(\tfrac{1}{2})^3_k}{64^kk!^3}\equiv (-1)^{(p^r-1)/2}\left\{5p^r+\frac{p^{3r}}{4}\sum_{k=1}^{(p^r-1)/2}\frac{21k-8}{k^3\binom{2k}{k}^3}\right\}\pmod{p^{r+3}}.
\end{align*}
\end{cor}
The paper is organized as follows. In Section~2, we present a new pair
of rational functions and use it to establish the required divisibility
result. Section~3 is devoted to the proof of Theorem~\ref{thm:main-k2}. There, we
symmetrize the parameters in a basic hypergeometric summation formula
by averaging, which then serves as the key ingredient in the proof.
In Section~4, we provide the proof of Theorem~\ref{thm:main-k2-2}. In the final section, we present several challenging conjectures.

\section{$q$-WZ Pair and Divisibility Result}
 Motivated by Osburn and Zudilin's work\cite{OZ-K2}, we define the following two rational functions in $q^m$ and $q^k$:
\begin{align*}
F(m,k)
&=
\frac{(1+q)(-1)^k q^{6m^2-2mk-k^2}}{(1-q)^3}
\frac{(q;q^2)_m^3(q;q^2)_{m+k}(q;q^2)_{m-k}^2}
     {(q^2;q^2)_{2m+1}(q^4;q^2)_{2m}(q^4;q^2)_{2m-k}}
\notag\\
&\quad\times
\Bigl[
(1-q^{4m+2})^2(1-q^{4m+2-2k})(1-q^{6m+1})
\notag\\
&\qquad\quad
-q^{6m-2k+1}(1-q^{2m+2k+1})(1-q^{2m+1})^2
 (1-q^{6m-2k+3})
\Bigr],
\\[1em]
G(m,k)
&=
\frac{(1+q)(-1)^k q^{6m^2-2mk-k^2+2}}{(1-q)^3}
\frac{(q;q^2)_m^3(q;q^2)_{m+k-1}(q;q^2)_{m-k+1}^2}
     {(q^2;q^2)_{2m+1}(q^4;q^2)_{2m}(q^4;q^2)_{2m-k+1}}
\notag\\
&\quad\times
\frac{(1-q^{4m})^2(1-q^{4m+2})^2
      (1-q^{4m+2-2k})(1-q^{4m+4-2k})}
     {(q-q^{2m+2-2k})^2},
\end{align*}
where we assume that $1/(q^d;q^d)_z=0$ for any negative integer $z$. It is straightforward to verify that
\begin{align}\label{eq:wz-rec}
    F(m,k-1)-F(m,k)=G(m+1,k)-G(m,k).
\end{align}

Using the two rational functions above, we shall prove the following result.
\begin{thm}\label{thm:k2_divi}
Let $n$ be a positive odd integer. Then
\begin{align*}
    \sum_{k=0}^{N}
q^{6k^2}
\frac{(q;q^2)_k^3}{(q^2;q^2)_k^3(-q^2;q)_{2k}^3}
\frac{(1+q^{1+2k})^3(1-q^{1+6k})-q^{1+6k}(1-q^{3+6k})}
{1-q}\equiv 0\pmod{[n]},
\end{align*}where $N=(n-1)/2$ or $n-1$.
\end{thm}
\begin{proof}
For the case \(N=(n-1)/2\), we first sum \eqref{eq:wz-rec} over \(m\) from \(0\) to \((n-1)/2\), and then over \(k\) from \(1\) to \(n+1\). 
Observing that $G(0,k)=0$ and $F(m,n+1)=0$ for $0\leqslant m\leqslant (n-1)/2$, we get
\begin{align*}
    \sum_{m=0}^{(n-1)/2}F(m,0)=\sum_{k=1}^{n+1}G\left(\frac{n+1}{2},k\right).
\end{align*}
A direct calculation gives
\begin{align*}
    G\left(\frac{n+1}{2},1\right)=-\frac{q^{(3n^2+4n-1)/2}(1+q)(q;q^2)_{(n+1)/2}^6}
{(1-q)^3(1-q^n)^2(q^2;q^2)_n(q^4;q^2)^2_{n-1}}.
\end{align*}
For any $d\mid n, d>1$, there is an odd integer $a$ such that $n=ad$. For a nonzero rational function $R(q)$, let $\nu_d(R(q))$ denote the exponent of $\Phi_d(q)$ in $R(q)$.
We then have
\begin{align*}
    \nu_d\left((q;q^2)_{(n+1)/2}\right)&=\frac{a+1}{2},\qquad
    \nu_d\left((q^2;q^2)_{n}\right)=a,\\
    \nu_d\left((q^4;q^2)_{n-1}\right)&=a,\qquad\qquad
    \nu_d\left(1-q^n\right)=1.
\end{align*}
It follows that 
\begin{align*}
    \nu_d\left(G\left(\frac{n+1}{2},1\right)\right)=6\cdot \frac{a+1}{2}-2-a-2a=1.
\end{align*}
Observing that $[n] = \prod_{\substack{d \mid n \\ d>1}} \Phi_d(q),$ we arrive at
\begin{align*}
    G\left(\frac{n+1}{2},1\right)\equiv 0 \pmod{[n]}.
\end{align*}
Attention is now turned to the treatment of $G\left(\frac{n+1}{2},k\right)$ for $2\leqslant k \leqslant n+1$.
It is clear that 
\begin{align*}
    G\left(\frac{n+1}{2},k\right)=G\left(\frac{n+1}{2},1\right)q^{-n(k-1)}\frac{(q^{-2n},q^{n+2};q^2)_{k-1}}{(q^{2-n};q^2)_{k-1}^2}.
\end{align*}
Similarly, we have
\begin{align*}
    \nu_d\left((q^{-2n};q^2)_{k-1}\right)&=\left\lceil\frac{k-1}{d}\right\rceil,\\
    \nu_d\left((q^{n+2};q^2)_{k-1}\right)&=\left\lfloor\frac{k-1}{d}\right\rfloor,\\
    \nu_d\left((q^{2-n};q^2)_{k-1}\right)&=\left\lfloor\frac{k-1}{d}\right\rfloor,
\end{align*}
where $\lfloor x\rfloor$ and $\lceil x\rceil$
denote the greatest integer not exceeding $x$ and the least integer
not less than $x$, respectively. That is,
\begin{align*}
    \nu_d\left(q^{-n(k-1)}\frac{(q^{-2n},q^{n+2};q^2)_{k-1}}{(q^{2-n};q^2)_{k-1}^2}\right)
    =\left\lceil\frac{k-1}{d}\right\rceil-\left\lfloor\frac{k-1}{d}\right\rfloor\geqslant0.
\end{align*}
The preceding inequality implies that 
\begin{align*}
      G\left(\frac{n+1}{2},k\right)\equiv 0 \pmod{[n]} \hspace{1em} \text{for $2\leqslant k \leqslant n+1$}.
\end{align*}
Thus, the case $N=(n-1)/2$ is established.

Similarly, we deal with the case $N=n-1$. Summing \eqref{eq:wz-rec} over \(m\) from \(0\) to \((n-1)\), and then over \(k\) from \(1\) to \(2n\),
we obtain
\begin{align*}
    \sum_{m=0}^{n-1}F(m,0)=\sum_{k=1}^{2n}G(n,k).
\end{align*}
With $a$ and $d$ defined as above, we have
\begin{align*}
    \nu_d\left(G(n,1)\right)&=\nu_d\left(-\frac{q^{6n^2-2n-1}(1+q)(q;q^2)_{n}^{6}}{(1-q)^3(1-q^{2n-1})^2(q^2;q^2)_{2n-1}(q^4;q^2)_{2n-2}^{2}}.\right)\\
    &=6\nu_d\left((q;q^2)_n\right)-\nu_d\left((q^2;q^2)_{2n-1}\right)-2\nu_d\left((q^4;q^2)_{2n-2}\right)\\
    &=6a-(2a-1)-2(2a-1)=3.
\end{align*}
Observe that, for $1\leqslant k\leqslant 2n$,
\begin{align*}
    G(n,k)=G(n,1)q^{-(2n-1)(k-1)}\frac{(q^{2-4n},q^{2n+1};q^2)_{k-1}}{(q^{3-2n};q^2)_{k-1}^{2}}.
\end{align*}
It is sufficient to show that
\begin{align*}
    \nu_d\left(G(n,1)\right)+\nu_d\left(q^{-(2n-1)(k-1)}\frac{(q^{2-4n},q^{2n+1};q^2)_{k-1}}{(q^{3-2n};q^2)_{k-1}^{2}}\right)\geqslant 1.
\end{align*}
Meanwhile, for $k-1=bd+s$ with $0\leqslant s\leqslant d-1$, the following result is immediate.
\begin{align*}
    \nu_d&\left(q^{-(2n-1)(k-1)}\frac{(q^{2-4n},q^{2n+1};q^2)_{k-1}}{(q^{3-2n};q^2)_{k-1}^{2}}\right)\\
    &=\left\lfloor\frac{k-1}{d}\right\rfloor+\left\lfloor\frac{k-1+(d-1)/2}{d}\right\rfloor-2\left\lfloor\frac{k+(d-1)/2}{d}\right\rfloor\\
    &=\begin{cases}
        0 &0\leqslant s\leqslant (d-3)/2,\\
        -2&s=(d-1)/2,\\
        -1&(d+1)/2\leqslant s\leqslant d-1,
    \end{cases}
\end{align*}
as desired.
\end{proof}

\section{Proof of Theorem~\ref{thm:main-k2}}
The following formula due to Wei\cite[Equation~(3.4)]{Wei} plays a crucial role in our proof.
\begin{align}\label{eq:Wei}
    \sum_{k=0}^{\infty}\frac{(a,b,q/a,q/b,c/a,c/b;q)_k}{(q;q)_{2k+1}(cq,cq^2/ab;q)_{2k}}q^{3k^2-k}\left(\frac{c^2}{ab}\right)^kC_k(a,b,c;q)=\frac{(c/a,c/b;q)_{\infty}}{(cq,cq^2/ab;q)_{\infty}},
\end{align}where
\begin{align*}
    C_k(a,b,c;q)=&(1-q^{2k}c)(1-q^{2k+1})(1-q^{2k+1}c/ab)(1-q^{3k}c/b)\\
    &-\frac{q^{3k}c}{a}(1-q^ka)(1-q^kc/b)(1-q^{k+1}/b)(1-q^{3k+1}c/a).
\end{align*}
Define
\[
H_m(q):=\sum_{j=1}^{m}\frac{q^{2j-1}}{1-q^{2j-1}},
\qquad
\widetilde{H}_m(q):=
\sum_{j=1}^{m}\frac{q^{2j-1}}{(1-q^{2j-1})^2}.
\]

We first give a $q$-supercongruence for a partially truncated sum.
\begin{thm}\label{thm:part-sum-cong}
    Let $n>1$ be an odd integer. Then
\begin{align}\label{eq:part-sum}
    &\sum_{k=0}^{(n-3)/2}q^{6k^2}\frac{(q;q^2)_k^3}{(q^2;q^2)_k^3(-q^2;q)_{2k}^3}\frac{(1+q^{1+2k})^3(1-q^{1+6k})-q^{1+6k}(1-q^{3+6k})}{1-q}\nonumber\\
    &\quad\equiv(-1)^{(n-1)/2}q^{(3n^2-12n+1)/4}(1+q)^4P_n(q)
   +(-1)^{(n-1)/2}q^{(n^2-6n+1)/4}(1+q)^3[n]\nonumber\\
&\qquad\times\left\{
\frac{5}{8}
+\frac{(3n-10)(1-q^n)}{16}
-\frac{(3n+1)(1-q^n)^2}{32}\right\}\pmod{\Phi_n(q)^4},
\end{align}    
where\begin{align*}
    P_n(q)
={}&
1-\frac{21}{8(1+q)}[n]
+\left\{
3(1-q)^2\widetilde{H}_{(n-1)/2}(q)
+\frac{33(1-q)}{16(1+q)}
\right\}[n]^2
\\
&+(1-q)^2
\left\{
3(1-q)\widetilde{H}_{(n-1)/2}(q)
-\frac{126\widetilde{H}_{(n-1)/2}(q)+5}
{16(1+q)}
\right\}[n]^3.
\end{align*}
\end{thm}
\begin{proof}
    For $\varepsilon, \delta\in \{1,-1\}$,  making the four parallel substitutions
    \[(a,b,c,q)=(qa^\varepsilon,qb^\delta,q^2,q^2)\] in \eqref{eq:Wei} and
    summing the resulting identities, we obtain
    \begin{align*}
        \sum_{k=0}^{\infty}\sum_{\varepsilon,\delta=\pm 1}^{}T_k^{\varepsilon,\delta}(a,b)=\sum_{\varepsilon,\delta=\pm 1}^{}\frac{(q/a^\varepsilon,q/b^\delta;q^2)_{\infty}}{(q^4,q^4/a^\varepsilon b^\delta;q^2)_{\infty}},
    \end{align*}where
    \begin{align*}
        T_k^{\varepsilon,\delta}(a,b)=\frac{q^{6k^2-2k}}{(q^2;q^2)_{2k+1}}\frac{(qa^\varepsilon,qb^\delta;q^2)_k(q/a^\varepsilon,q/b^\delta;q^2)_k^2}{(q^4,q^4/a^\varepsilon b^\delta;q^2)_{2k}}\left(\frac{q^2}{a^\varepsilon b^\delta}\right)^kC_k^{\varepsilon,\delta}(a,b)
    \end{align*}with
    \begin{align*}
        C_k^{\varepsilon,\delta}(a,b)=&(1-q^{4k+2})^2(1-q^{4k+2}a^{-\varepsilon}b^{-\delta})(1-q^{6k+1}b^{-\delta})\\
        &-q^{6k+1}a^{-\varepsilon}(1-q^{2k+1}a^\varepsilon)(1-q^{2k+1}b^{-\delta})^2(1-q^{6k+3}a^{-\varepsilon}).
    \end{align*}    
    Using the following two identities, 
    \begin{align*}
        (1-q^{2k+1})^3&\left[(1+q^{2k+1})^3(1-q^{6k+1})-q^{6k+1}(1-q^{6k+3})\right]\\
        &=(1-q^{4k+2})^3(1-q^{6k+1})-q^{6k+1}(1-q^{2k+1})^3(1-q^{6k+3})
    \end{align*}
    and 
    \begin{align*}
        \frac{(q;q^2)_k^3}{(q^2;q^2)^3_k(-q^2;q)_{2k}^3(1-q^2)}=\frac{(q;q^2)_k^6(1-q^{2k+1})^3}{(q^2;q^2)_{2k+1}(q^4;q^2)_{2k}^2(1-q)^3},
    \end{align*}
    the left-side of \eqref{eq:part-sum} can be written as
    \begin{align}\label{eq:first-iden}
        \sum_{k=0}^{(n-3)/2}&q^{6k^2}\frac{(q;q^2)_k^3}{(q^2;q^2)_k^3(-q^2;q)_{2k}^3}\frac{(1+q^{1+2k})^3(1-q^{1+6k})-q^{1+6k}(1-q^{3+6k})}{1-q}\nonumber\\
        &=\frac{1+q}{4(1-q)^3}\sum_{k=0}^{(n-3)/2}\sum_{\varepsilon,\delta=\pm 1}T_k^{\varepsilon,\delta}(1,1).
    \end{align}

    For $a=q^n$ or $q^{-n}$, we obtain the following identity,
    \begin{align*}
        \sum_{k=0}^{(n-3)/2}\sum_{\varepsilon,\delta=\pm 1}^{}T_k^{\varepsilon,\delta}(q^n,b)=\frac{(bq;q^2)_{(n+3)/2}+(q/b;q^2)_{(n+3)/2}}{(q^4;q^2)_{(n-3)/2}}-\sum_{\varepsilon,\delta=\pm 1}^{}T_{(n-1)/2}^{\varepsilon,\delta}(q^n,b).
    \end{align*}
    Since $1-aq^n$ and $a-q^n$ are coprime, we obtain the following congruence
    modulo $(1-aq^n)(a-q^n)$,
    \begin{align*}
        \sum_{k=0}^{(n-3)/2}\sum_{\varepsilon,\delta=\pm 1}^{}T_k^{\varepsilon,\delta}(a,b)\equiv\frac{(bq;q^2)_{(n+3)/2}+(q/b;q^2)_{(n+3)/2}}{(q^4;q^2)_{(n-3)/2}}-\sum_{\varepsilon,\delta=\pm 1}^{}T_{(n-1)/2}^{\varepsilon,\delta}(q^n,b).
    \end{align*}
    Repeating the above argument with respect to the parameter $b$, we arrive at the following congruence modulo $(1-bq^n)(b-q^n)$,
    \begin{align*}
        \sum_{k=0}^{(n-3)/2}\sum_{\varepsilon,\delta=\pm 1}^{}T_k^{\varepsilon,\delta}(a,b)\equiv\frac{(aq;q^2)_{(n+3)/2}+(q/a;q^2)_{(n+3)/2}}{(q^4;q^2)_{(n-3)/2}}-\sum_{\varepsilon,\delta=\pm 1}^{}T_{(n-1)/2}^{\varepsilon,\delta}(a,q^n).
    \end{align*}
    Using the following relations, which were noted by Wei\cite{Wei-87},
    \begin{equation*}
    \frac{(1-bq^{n})(b-q^{n})(-1-a^2+aq^{n})}
    {(a-b)(1-ab)}
    \equiv 1 \pmod{(1-aq^n)(a-q^{n})},
    \end{equation*}
    \begin{equation*}\label{eq:ab-relation2}
    \frac{(1-aq^{n})(a-q^{n})(-1-b^2+bq^{n})}
    {(b-a)(1-ba)}
    \equiv 1 \pmod{(1-bq^{n})(b-q^{n})},
    \end{equation*}
    together with the Chinese remainder theorem for coprime polynomials\cite{Guo2020FourthPower},  we can deduce the following $q$-supercongruence: modulo $(1-aq^n)(a-q^n)(1-bq^n)(b-q^n)$,
    \begin{align*}
        \sum_{k=0}^{(n-3)/2}\sum_{\varepsilon,\delta=\pm 1}^{}T_k^{\varepsilon,\delta}(a,b)\equiv &\frac{(1-bq^{n})(b-q^{n})(-1-a^2+aq^{n})}{(a-b)(1-ab)}\\
        &\times\left\{\frac{(bq;q^2)_{(n+3)/2}+(q/b;q^2)_{(n+3)/2}}{(q^4;q^2)_{(n-3)/2}}-\sum_{\varepsilon,\delta=\pm 1}^{}T_{(n-1)/2}^{\varepsilon,\delta}(q^n,b)\right\}\\
        &+\frac{(1-aq^{n})(a-q^{n})(-1-b^2+bq^{n})}{(b-a)(1-ba)}\\
        &\times\left\{\frac{(aq;q^2)_{(n+3)/2}+(q/a;q^2)_{(n+3)/2}}{(q^4;q^2)_{(n-3)/2}}-\sum_{\varepsilon,\delta=\pm 1}^{}T_{(n-1)/2}^{\varepsilon,\delta}(a,q^n)\right\}.
    \end{align*}
    Since
\(
\sum_{\varepsilon,\delta=\pm 1}
T_{(n-1)/2}^{\varepsilon,\delta}(q^n,1)
=
\sum_{\varepsilon,\delta=\pm 1}
T_{(n-1)/2}^{\varepsilon,\delta}(1,q^n)
\)
and
\[
\frac{(1-bq^{n})(b-q^{n})(-1-a^2+aq^{n})}{(a-b)(1-ab)}
+\frac{(1-aq^{n})(a-q^{n})(-1-b^2+bq^{n})}{(b-a)(1-ba)}
=1,
\]
the last congruence, upon setting $b=1$, can be reformulated  modulo $\Phi_n(q)^2(1-aq^n)(a-q^n)$ as follows:
    \begin{align}\label{eq:Ta1}
        \sum_{k=0}^{(n-3)/2}\sum_{\varepsilon,\delta=\pm 1}^{}T_k^{\varepsilon,\delta}(a,1)\equiv
        &\frac{(q;q^2)_{(n+3)/2}+(q;q^2)_{(n+3)/2}}{(q^4;q^2)_{(n-3)/2}}-\sum_{\varepsilon,\delta=\pm 1}^{}T_{(n-1)/2}^{\varepsilon,\delta}(1,q^n)\nonumber\\
        &+\frac{(1-aq^{n})(a-q^{n})(q^{n}-2)}{(1-a)^2}\nonumber\\
        &\times\Biggl\{\frac{(aq;q^2)_{(n+3)/2}+(q/a;q^2)_{(n+3)/2}}{(q^4;q^2)_{(n-3)/2}}-\sum_{\varepsilon,\delta=\pm 1}^{}T_{(n-1)/2}^{\varepsilon,\delta}(a,q^n)\nonumber\\
        &-\frac{(q;q^2)_{(n+3)/2}+(q;q^2)_{(n+3)/2}}{(q^4;q^2)_{(n-3)/2}}+\sum_{\varepsilon,\delta=\pm 1}^{}T_{(n-1)/2}^{\varepsilon,\delta}(1,q^n)\Biggr\}.
    \end{align}
Observe that
\[
\frac{(aq;q^2)_{(n+3)/2}+(q/a;q^2)_{(n+3)/2}}
     {(q^4;q^2)_{(n-3)/2}}
\]
and
\[
\sum_{\varepsilon,\delta=\pm 1}
T_{(n-1)/2}^{\varepsilon,\delta}(a,q^n)
\]
are invariant under $a\mapsto a^{-1}$; hence 
\begin{align*}
    \left.\left\{\frac{(aq;q^2)_{(n+3)/2}+(q/a;q^2)_{(n+3)/2}}{(q^4;q^2)_{(n-3)/2}}-\sum_{\varepsilon,\delta=\pm 1}^{}T_{(n-1)/2}^{\varepsilon,\delta}(a,q^n)\right\}^{'}\right|_{a=1}=0.
\end{align*}
For a function $R(a)$ that is analytic at $a=1$, we have
\[
R(a)
=
R(1)+R'(1)(a-1)+\frac{R''(1)}{2}(a-1)^2
+O\bigl((a-1)^3\bigr).
\]
Therefore, letting $a\to1$ in \eqref{eq:Ta1}, we obtain, modulo $\Phi_n(q)^4$,
\begin{align}\label{eq:lima-1}
    \sum_{k=0}^{(n-3)/2}&\sum_{\varepsilon,\delta=\pm 1}^{}T_k^{\varepsilon,\delta}(1,1)  \nonumber\\
    &\equiv\frac{2(q;q^2)_{(n+3)/2}}{(q^4;q^2)_{(n-3)/2}}-\sum_{\varepsilon,\delta=\pm 1}^{}T_{(n-1)/2}^{\varepsilon,\delta}(1,q^n)
    +\frac{(1-q^n)^2(q^n-2)}{2}\nonumber\\
    &\hspace{1em}\times \left.\left\{\frac{(aq;q^2)_{(n+3)/2}+(q/a;q^2)_{(n+3)/2}}{(q^4;q^2)_{(n-3)/2}}-\sum_{\varepsilon,\delta=\pm 1}^{}T_{(n-1)/2}^{\varepsilon,\delta}(a,q^n)\right\}^{''}\right|_{a=1}
\end{align}

Before differentiating, we cancel the common factors $1-a^{\pm1}q^n, 1-a^{\pm1}q^{3n}$ and $1-a^{\pm1}q^{3n-2}$ appearing in the above congruence. 
The resulting rational function is analytic at $a=1$, so that the following results are legitimate.
\begin{align}
    &\sum_{\varepsilon,\delta=\pm 1}^{}T_{(n-1)/2}^{\varepsilon,\delta}(1,q^n)=2\left(\Omega_{1,n}+\Omega_{2,n}\right),\label{eq:lima-1-right-second}\\
    &\left.\left\{\frac{(aq;q^2)_{(n+3)/2}+(q/a;q^2)_{(n+3)/2}}{(q^4;q^2)_{(n-3)/2}}\right\}^{''}\right|_{a=1}=M_{1,n},\\
    &\left.\left\{\sum_{\varepsilon,\delta=\pm 1}^{}T_{(n-1)/2}^{\varepsilon,\delta}(a,q^n)\right\}^{''}\right|_{a=1}=2\left(\Omega_{1,n}N_{1,n}+\Omega_{2,n}N_{2,n}\right),
\end{align}
where
\begin{align*}
    M_{1,n}
={}&
\frac{2(q;q^2)_{(n-3)/2}(1-q^{n+2})(1-q^{n-2})}
     {(q^4;q^2)_{(n-3)/2}}
\Biggl\{
q^n\left(
2H_{(n-1)/2}(q)
+\frac{2q^{n+2}}{1-q^{n+2}}-1
\right)
\\[-2pt]
&
+(1-q^n)
\left[
\left(
H_{(n-1)/2}(q)
+\frac{q^{n+2}}{1-q^{n+2}}
\right)^2
-\widetilde{H}_{(n-1)/2}(q)
-\frac{q^{n+2}}{(1-q^{n+2})^2}
\right]
\Biggr\},\\[6pt]
N_{1,n}
={}&
\left(H_{(n-3)/2}(q)-1\right)^2
-\widetilde{H}_{(n-3)/2}(q)
-\frac{2q^{n-2}}{(1-q^{n-2})^2},\\[6pt]
N_{2,n}
={}&
\left(
-H_{(n-1)/2}(q)
+\sum_{j=1}^{n-3}\frac{q^{n+2+2j}}{1-q^{n+2+2j}}
+\frac{n-1}{2}
\right)^2
-3\widetilde{H}_{(n-1)/2}(q)
+\sum_{j=1}^{n-3}
\frac{q^{n+2+2j}}{(1-q^{n+2+2j})^2},\\[6pt]
\Omega_{1,n}
={}&
\frac{(-1)^{(n-3)/2}q^{(3n^2-16n+17)/4}
(q;q^2)_{(n-1)/2}(q^2;q^2)_{(n-1)/2}(1-q^{n-2})}
{(q^4;q^2)_{n-3}},\\
\Omega_{2,n}
={}&
\frac{(-1)^{(n-1)/2}q^{7(n-1)^2/4}
(q;q^2)_{(n-1)/2}^{3}(1-q^2)}
{(q^2;q^2)_{(n-1)/2}(q^{n+4};q^2)_{n-3}}.
\end{align*}
Set $x=1-q^n$. In what follows, we expand the above five quantities in
powers of $x$.

We first consider $M_{1,n}$,
\begin{align*}
\frac{2(q;q^2)_{(n-3)/2}(1-q^{n+2})(1-q^{n-2})}
     {(q^4;q^2)_{(n-3)/2}}
={}&
2(-1)^{(n-1)/2}q^{(n^2-6n+1)/4}(1-q^2)^2\left(1-\frac{x}{1-q^2}\right)
\\
&\times
\left(1+\frac{q^2x}{1-q^2}\right)
\prod_{j=1}^{(n-3)/2}
\left(1-\frac{x}{1-q^{2j-1}}\right)^{-1}\\
={}&2(-1)^{(n-1)/2}q^{(n^2-6n+1)/4}(1-q^2)^2\\
&\times\left[1+\left(\sum_{j=1}^{(n-3)/2}\frac{1}{1-q^{2j-1}}-1\right)x+O(x^2)\right],\\
H_{(n-1)/2}(q)+\frac{q^{n+2}}{1-q^{n+2}}
={}&
H_{(n-3)/2}(q)
+\frac{q^{n-2}}{1-q^{n-2}}
+\frac{q^{n+2}}{1-q^{n+2}}
\\
={}&
H_{(n-3)/2}(q)-1
-\frac{2q^2}{(1-q^2)^2}x
+O(x^2),
\\[6pt]
\widetilde{H}_{(n-1)/2}(q)
+\frac{q^{n+2}}{(1-q^{n+2})^2}
={}&
\widetilde{H}_{(n-3)/2}(q)
+\frac{2q^2}{(1-q^2)^2}
+O(x^2).
\end{align*}
Combining the above three identities, we obtain
\begin{align}\label{eq:M}
M_{1,n}
&={}
2(-1)^{(n-1)/2}q^{(n^2-6n+1)/4}(1-q^2)^2
\Biggl\{
2H_{(n-3)/2}(q)-3\nonumber
\\
&\quad
+\Biggl[
\left(H_{(n-3)/2}(q)-2\right)^2
-\widetilde{H}_{(n-3)/2}(q)
-\frac{6q^2}{(1-q^2)^2}\nonumber
\\
&\quad
+\left(
\frac{n-5}{2}+H_{(n-3)/2}(q)
\right)
\left(
2H_{(n-3)/2}(q)-3
\right)
\Biggr]x
\Biggr\}
+O(x^2).
\end{align}
Similarly, we obtain the corresponding results for $N_{1,n}$, $N_{2,n}$, $\Omega_{1,n}$, and $\Omega_{2,n}$.
\begin{align}
    N_{1,n}
={}&
\left(H_{(n-3)/2}(q)-1\right)^2
-\widetilde{H}_{(n-3)/2}(q)
-\frac{2q^2}{(1-q^2)^2}
-\frac{2q^2(1+q^2)}{(1-q^2)^3}x
+O(x^2),\\
N_{2,n}
={}&
\left(
1+\frac{1}{1-q^2}
-H_{(n-3)/2}(q)
\right)^2
-\widetilde{H}_{(n-3)/2}(q)
-\frac{3q^2}{(1-q^2)^2}\nonumber
\\
&\quad +
\Biggl\{
2\left(
1+\frac{1}{1-q^2}
-H_{(n-3)/2}(q)
\right)
\left(
\frac{q^2}{(1-q^2)^2}
-4\widetilde{H}_{(n-3)/2}(q)
\right)\nonumber
\\
&\quad-\frac{3q^2(1+q^2)}{(1-q^2)^3}
\Biggr\}x
+O(x^2),\\
\Omega_{1,n}
={}&
-(-1)^{(n-1)/2}q^{(n^2-6n+1)/4}(1-q^2)^3
\Bigg\{
1
+\left[
-\frac{n-5}{2}
-\frac{2}{1-q^2}
-H_{(n-3)/2}(q)
\right]x\nonumber
\\
&
+\Biggl[
-\frac{n-5}{4}
-\frac{1}{(1-q^2)^2}
+\frac{1}{2}
\left(
\widetilde{H}_{(n-3)/2}(q)-H_{(n-3)/2}(q)
\right)\nonumber
\\
&
+\frac{1}{2}
\left(
-\frac{n-5}{2}
-\frac{2}{1-q^2}
-H_{(n-3)/2}(q)
\right)^2\nonumber
\Biggr]x^2\\
&+\Biggl[
-\frac{n-5}{6}
-\frac{2}{3(1-q^2)^3}
-\frac{1}{6}
\sum_{j=1}^{(n-3)/2}
\frac{q^{2j-1}(1+q^{2j-1})}
     {(1-q^{2j-1})^3}\nonumber\\
     &
+\frac{1}{2}\widetilde{H}_{(n-3)/2}(q)
-\frac{1}{3}H_{(n-3)/2}(q)+\left(
-\frac{n-5}{2}
-\frac{2}{1-q^2}
-H_{(n-3)/2}(q)
\right)\nonumber
\\
&\times
\Biggl[
-\frac{n-5}{4}
-\frac{1}{(1-q^2)^2}
+\frac{1}{2}
\left(
\widetilde{H}_{(n-3)/2}(q)-H_{(n-3)/2}(q)
\right)
\Biggr]\nonumber
\\
&
+\frac{1}{6}
\left(
-\frac{n-5}{2}
-\frac{2}{1-q^2}
-H_{(n-3)/2}(q)
\right)^3
\Biggr]x^3
\Bigg\}+O(x^4),
\end{align}
\begin{align}
\Omega_{2,n}
={}&
-(-1)^{(n-1)/2}q^{(n^2-6n+1)/4}(1-q^2)^3
\Biggl\{
1
+\left[
H_{(n-3)/2}(q)
-\frac{n-1}{2}
-\frac{3}{1-q^2}
\right]x\nonumber
\\
&
+\Biggl[
\frac{1}{2}
\left(
H_{(n-3)/2}(q)
-\frac{n-1}{2}
+9\widetilde{H}_{(n-3)/2}(q)
-\frac{3}{(1-q^2)^2}
\right)\nonumber
\\
&
+\frac{1}{2}
\left(
H_{(n-3)/2}(q)
-\frac{n-1}{2}
-\frac{3}{1-q^2}
\right)^2
\Biggr]x^2\nonumber
\\
&
+\Biggl[
\frac{1}{3}
\left(
H_{(n-3)/2}(q)
-\frac{n-1}{2}
\right)
+\frac{9}{2}
\widetilde{H}_{(n-3)/2}(q)\nonumber
\\
&
+\frac{1}{6}
\sum_{j=1}^{(n-3)/2}
\frac{q^{2j-1}(1+q^{2j-1})}{(1-q^{2j-1})^3}
-\frac{1}{(1-q^2)^3}
+\left(
H_{(n-3)/2}(q)
-\frac{n-1}{2}
-\frac{3}{1-q^2}
\right)\nonumber
\\
&
\times\frac{1}{2}
\left(
H_{(n-3)/2}(q)
-\frac{n-1}{2}
+9\widetilde{H}_{(n-3)/2}(q)
-\frac{3}{(1-q^2)^2}
\right)\nonumber
\\
&
+\frac{1}{6}
\left(
H_{(n-3)/2}(q)
-\frac{n-1}{2}
-\frac{3}{1-q^2}
\right)^3
\Biggr]x^3
\Biggr\}+O(x^4),
\end{align}
as well as the following final identity that we need,
\begin{align}\label{eq:lima-1-right-first}
\frac{2(q;q^2)_{(n+3)/2}}{(q^4;q^2)_{(n-3)/2}}
={}&
(-1)^{(n-1)/2}q^{(n^2-6n+1)/4}(1-q^2)^2
\Biggl\{
2x
+2\bigg[
\frac{n-5}{2}
+H_{(n-3)/2}(q)
\bigg]x^2\nonumber
\\
&
+\Biggl[
\bigg(
\frac{n-3}{2}
+H_{(n-3)/2}(q)
\bigg)^2
-\bigg(
\frac{n-3}{2}
+H_{(n-3)/2}(q)
\bigg)\nonumber
\\
&
+\widetilde{H}_{(n-3)/2}(q)
-\frac{2q^2}{(1-q^2)^2}
\Biggr]x^3
\Biggr\}+O(x^4).
\end{align}

Substituting $\eqref{eq:lima-1-right-second}$--$\eqref{eq:lima-1-right-first}$ into $\eqref{eq:lima-1}$, we obtain
\begin{align}\label{eq:part-sum-cong}
&\frac{1}{4(1-q)^3}
\sum_{k=0}^{(n-3)/2}
\sum_{\varepsilon,\delta=\pm 1}
T_k^{\varepsilon,\delta}(1,1)\nonumber\\
&\quad\equiv{}
(-1)^{(n-1)/2}q^{(n^2-6n+1)/4}(1+q)^3
\Biggl\{
1-\frac{n-3}{2}x-\frac{21}{8(1+q)}[n]\nonumber
\\
&\qquad
+\frac{(n-3)(n-5)}{8}x^2
+\frac{21(n-3)}{16(1+q)}x[n]
+\left[
3(1-q)^2\widetilde{H}_{(n-1)/2}(q)
+\frac{33(1-q)}{16(1+q)}
\right][n]^2\nonumber
\\
&\qquad
-\frac{(n-3)(n-5)(n-7)}{48}x^3
-\frac{21(n-3)(n-5)}{64(1+q)}x^2[n]\nonumber
\\
&\qquad
-\frac{n-3}{2}
\left[
3(1-q)^2\widetilde{H}_{(n-1)/2}(q)
+\frac{33(1-q)}{16(1+q)}
\right]x[n]^2\nonumber
\\
&\qquad
+(1-q)^2
\Biggl[
3(1-q)\widetilde{H}_{(n-1)/2}(q)
-\frac{126\widetilde{H}_{(n-1)/2}(q)+5}
{16(1+q)}
\Biggr][n]^3
\Biggr\}\nonumber
\\
&\qquad+
(-1)^{(n-1)/2}q^{(n^2-6n+1)/4}(1+q)^2[n]
\left[
\frac{5}{8}
+\frac{3n-10}{16}x
-\frac{3n+1}{32}x^2
\right]
\pmod{\Phi_n(q)^4}.
\end{align}
By an argument similar to that above, we treat $(1-x)^{(n-3)/2}P_n(q)$ and obtain
\begin{align}\label{eq:P-expand}
(1-x)^{(n-3)/2}&P_n(q)\nonumber\\
\equiv{}&
1-\frac{n-3}{2}x-\frac{21}{8(1+q)}[n]+\frac{(n-3)(n-5)}{8}x^2
+\frac{21(n-3)}{16(1+q)}x[n]\nonumber
\\
&+\left[
3(1-q)^2\widetilde{H}_{(n-1)/2}(q)
+\frac{33(1-q)}{16(1+q)}
\right][n]^2\nonumber\\
    &-\frac{(n-3)(n-5)(n-7)}{48}x^3
-\frac{21(n-3)(n-5)}{64(1+q)}x^2[n]\nonumber\\
&-\frac{n-3}{2}
\left[
3(1-q)^2\widetilde{H}_{(n-1)/2}(q)
+\frac{33(1-q)}{16(1+q)}
\right]x[n]^2
\nonumber\\
&+(1-q)^2
\left[
3(1-q)\widetilde{H}_{(n-1)/2}(q)
-\frac{126\widetilde{H}_{(n-1)/2}(q)+5}
{16(1+q)}
\right][n]^3\pmod{\Phi_n(q)^4}.
\end{align}
It is immediate that the expression enclosed in braces on the
right-hand side of \eqref{eq:part-sum-cong} coincides exactly  with the expression in
\eqref{eq:P-expand}. Therefore, we obtain the following $q$-congruence modulo $\Phi_n(q)^4$,
\begin{align*}
    &\frac{1}{4(1-q)^3}\sum_{k=0}^{(n-3)/2}\sum_{\varepsilon,\delta=\pm 1}T_k^{\varepsilon,\delta}(1,1)\\
    &\quad\equiv(-1)^{(n-1)/2}q^{(3n^2-12n+1)/4}(1+q)^3P_n(q)\\
    &\qquad +(-1)^{(n-1)/2}q^{(n^2-6n+1)/4}(1+q)^2[n]
\left\{
\frac{5}{8}
+\frac{(3n-10)(1-q^n)}{16}
-\frac{(3n+1)(1-q^n)^2}{32}\right\}.
\end{align*}

The proof of Theorem~\ref{thm:part-sum-cong} is completed by the above $q$-supercongruence and identity \eqref{eq:first-iden}.
\end{proof}

The following result is also needed.
\begin{lem}\label{lem:k2-tail}
    Let $n>1$ be an odd integer. Then 
    \begin{align*}
        q^{3(n-1)^2/2}&\frac{(q;q^2)^3_{(n-1)/2}(1-q)^{-1}}{(q^2;q^2)^3_{(n-1)/2}(-q^2;q)_{n-1}^3}\left[(1+q^n)^3(1-q^{3n-2})-q^{3n-2}(1-q^{3n})\right]\\
    &\equiv (-1)^{(n+1)/2}q^{(3n^2-12n+1)/4}(1+q)^4P_n(q) \pmod{\Phi_n(q)^4},
    \end{align*}where $P_n(q)$ is defined in Theorem~\ref{thm:part-sum-cong}.
\end{lem}
\begin{proof}
The entire proof is based on the substitution $x=1-q^n$.    

We first observe that
\begin{align}\label{eq:tail-1}
        &\hspace{-1em}\frac{(q;q^2)_{(n-1)/2}}{(q^2;q^2)_{(n-1)/2}(-q^2;q)_{n-1}}\nonumber\\
        &=\frac{1+q}{1+q^n}\prod_{\substack{1\leqslant r\leqslant n-2\\ r \hspace{0.3em}\text{odd}}}^{}\frac{(1-q^r)^2}{(1-q^{n-r})(1-q^{n+r})}\nonumber\\
        &=\frac{1+q}{1+q^n}\prod_{\substack{1\leqslant r\leqslant n-2\\ r \hspace{0.3em}\text{odd}}}^{}\frac{1}{-q^{-r}\left(1-\frac{1-q^n}{1-q^r}\right)\left(1+\frac{q^r(1-q^n)}{1-q^r}\right)}\nonumber\\
        &=\frac{1+q}{1+q^n}\prod_{\substack{1\leqslant r\leqslant n-2\\ r \hspace{0.3em}\text{odd}}}^{}-q^r\left(1-x-\frac{q^r}{(1-q^r)^2}x^2\right)^{-1}\nonumber\\
        &\equiv\frac{1+q}{1+q^n}(-1)^{(n-1)/2}q^{(n-1)^2/4}\nonumber\\
        &\quad\times\prod_{\substack{1\leqslant r\leqslant n-2\\ r \hspace{0.3em}\text{odd}}}^{}\left[1+x+\left(1+\frac{q^r}{(1-q^r)^2}\right)x^2+\left(1+\frac{2q^r}{(1-q^r)^2}\right)x^3\right]\nonumber\\
        &\equiv\frac{1+q}{1+q^n}(-1)^{(n-1)/2}q^{n(n-1)/2-(n^2-1)/4}\Biggl[1+\frac{n-1}{2}x+\left(\widetilde{H}_{(n-1)/2}(q)+\frac{n^2-1}{8}\right)x^2\nonumber\\
        &\quad+\left(\frac{n+1}{2}\widetilde{H}_{(n-1)/2}(q)+\frac{(n-1)(n+1)(n+3)}{48}\right)x^3\Biggr]\nonumber\\
        &\equiv\frac{1+q}{1+q^n}(-1)^{(n-1)/2}q^{(1-n^2)/4}(1-x)^{(n-1)/2}\Biggl[1+\frac{n-1}{2}x+\left(\widetilde{H}_{(n-1)/2}(q)+\frac{n^2-1}{8}\right)x^2\nonumber\\
        &\quad+\left(\frac{n+1}{2}\widetilde{H}_{(n-1)/2}(q)+\frac{(n-1)(n+1)(n+3)}{48}\right)x^3\Biggr]\nonumber\\
        &\equiv \frac{1+q}{1+q^n}(-1)^{(n-1)/2}q^{(1-n^2)/4}\left(1+\widetilde{H}_{(n-1)/2}(q)x^2+\widetilde{H}_{(n-1)/2}(q)x^3\right)\pmod{\Phi_n(q)^4}.
    \end{align}
In the above argument, we used the fact that $\widetilde{H}_{(n-1)/2}(q)=\sum_{\substack{1\leqslant r\leqslant n-2\\ r \hspace{0.3em}\text{odd}}}^{}q^r/(1-q^r)^2$.

Meanwhile, we have
\begin{align}\label{eq:tail-2}
    &\hspace{-1em}\frac{(1+q^n)^3(1-q^{3n-2})-q^{3n-2}(1-q^{3n})}{(1+q^n)^3}\nonumber\\
    &=1-q^{3n-2}-q^{3n-2}\frac{1-q^{3n}}{(1+q^n)^3}\nonumber\\
    &\equiv 1-q^{-2}+\frac{21}{8}q^{-2}x-\frac{33}{16}q^{-2}x^2+\frac{5}{16}q^{-2}x^3\pmod{\Phi_n(q)^4}.
\end{align}
The above derivation uses the facts that $q^{3n}=1-3x+3x^2-x^3$ and 
\begin{align*}
    \frac{1}{(1+q^n)^3}=\frac{1}{(2-x)^3}=\frac{1}{8}\left(1-\frac{x}{2}\right)^{-3}\equiv \frac18+\frac{3}{16}x+\frac{3}{16}x^2+\frac{5}{32}x^3\pmod{\Phi_n(q)^4}.
\end{align*}
Combining \eqref{eq:tail-1} and \eqref{eq:tail-2}, we obtain 
\begin{align*}
    q^{3(n-1)^2/2}&\frac{(q;q^2)^3_{(n-1)/2}(1-q)^{-1}}{(q^2;q^2)^3_{(n-1)/2}(-q^2;q)_{n-1}^3}\left[(1+q^n)^3(1-q^{3n-2})-q^{3n-2}(1-q^{3n})\right]\\
    &\equiv(-1)^{(n+1)/2}q^{(3n^2-12n+1)/4}(1+q)^4
\Biggl\{
1-\frac{21}{8(1+q)}[n]
\\
&\quad
+\left[
3(1-q)^2
\widetilde{H}_{(n-1)/2}(q)
+\frac{33(1-q)}{16(1+q)}
\right][n]^2
\\
&\quad
+(1-q)^2
\Biggl[
3(1-q)
\widetilde{H}_{(n-1)/2}(q)
-\frac{
126\widetilde{H}_{(n-1)/2}(q)+5}
{16(1+q)}
\Biggr][n]^3
\Biggr\}\\
&=(-1)^{(n+1)/2}q^{(3n^2-12n+1)/4}(1+q)^4P_n(q) \pmod{\Phi_n(q)^4},
\end{align*}
as desired.

\end{proof}

\begin{proof}[Proof of Theorem~\ref{thm:main-k2}]
    The case $n=1$ of Theorem~1.1 is immediate. Henceforth, we assume that $n>1$.
    With the aid of Theorem~\ref{thm:part-sum-cong} and Lemma~\ref{lem:k2-tail}, we readily obtain the following result.
\begin{align}\label{eq:come-sum-phi}
    &\sum_{k=0}^{(n-1)/2}q^{6k^2}\frac{(q;q^2)_k^3}{(q^2;q^2)_k^3(-q^2;q)_{2k}^3}\frac{(1+q^{1+2k})^3(1-q^{1+6k})-q^{1+6k}(1-q^{3+6k})}{1-q}\nonumber\\
    &\quad\equiv(-1)^{(n-1)/2}q^{(n^2-6n+1)/4}(1+q)^3[n]\nonumber\\
&\qquad\times\left\{
\frac{5}{8}
+\frac{(3n-10)(1-q^n)}{16}
-\frac{(3n+1)(1-q^n)^2}{32}\right\}\pmod{\Phi_n(q)^4}.
\end{align}
Observe that, modulo $\Phi_n(q)^3$,
\begin{align*}
    q^{(n^2-6n+1)/4}&=q^{(1-n^2)/4}q^{n(n-3)/2}=q^{(1-n^2)/4}(1-(1-q^n))^{(n-3)/2}\\
    &\equiv q^{(1-n^2)/4}\left(1-\frac{n-3}{2}(1-q^n)+\frac{(n-3)(n-5)}{8}(1-q^n)^2\right).
\end{align*}
Substituting the above result into \eqref{eq:come-sum-phi}, we obtain
\begin{align*}
    &\sum_{k=0}^{(n-1)/2}
q^{6k^2}
\frac{(q;q^2)_k^3}{(q^2;q^2)_k^3(-q^2;q)_{2k}^3}
\frac{(1+q^{1+2k})^3(1-q^{1+6k})-q^{1+6k}(1-q^{3+6k})}
{1-q}\\
&\hspace{1em}\equiv (-1)^{(n-1)/2} q^{(1-n^2)/4}(1+q)^3[n]\\
&\hspace{2em}\times\left\{
\frac{5}{8}
-\frac{(2n-5)(1-q)}{16}[n]
-\frac{(n^2+8n-13)(1-q)^2}{64}[n]^2
\right\} \pmod{\Phi_n(q)^4}.
\end{align*}
Moreover, Theorem~\ref{thm:k2_divi} gives the desired congruence
modulo $[n]$. Since
\[
\operatorname{lcm}\bigl([n],\Phi_n(q)^4\bigr)
=[n]\Phi_n(q)^3,
\]
combining the two congruences completes the proof.
\end{proof}

\section{Proof of Theorem~\ref{thm:main-k2-2}}
    The following result follows readily from Theorem~\ref{thm:main-k2}.
\begin{align}\label{eq:k2-half-1}
    &\sum_{k=0}^{(n-1)/2}
q^{6k^2}
\frac{(q;q^2)_k^3}{(q^2;q^2)_k^3(-q^2;q)_{2k}^3}
\frac{(1+q^{1+2k})^3(1-q^{1+6k})-q^{1+6k}(1-q^{3+6k})}{1-q}\nonumber\\
&\hspace{1em}\equiv (-1)^{(n-1)/2} q^{(1-n^2)/4}(1+q)^3[n]\nonumber\\
&\hspace{2em}\times\left\{
\frac{5}{8}
-\frac{(2n-5)(1-q)}{16}[n]
-\frac{(n^2+8n-13)(1-q)^2}{64}[n]^2
\right\} \pmod{\Phi_n(q)^4}.
\end{align}
For notational convenience, let $S(n,q)$ denote the sum of the summand on the left-hand side of \eqref{eq:k2-half-1} over $k=(n+1)/2,\dots,n-1$. 
Then, we have 
\begin{align*}
    S(n,q)&=\sum_{k=1}^{(n-1)/2}q^{6((n-1)/2+k)^2}\frac{(q;q^2)^3_{(n-1)/2+k}}{(q^2;q^2)^3_{(n-1)/2+k}(-q^2;q)^3_{(n-1)+2k}}\\
    &\quad \times \frac{(1+q^{n+2k})^3(1-q^{3n-2+6k})-q^{3n-2+6k}(1-q^{3n+6k})}{1-q}\\
    &=\frac{(1-q^n)^3(q;q^2)_{(n-1)/2}^3}{(q^2;q^2)_{(n-1)/2}^3(-q^2;q)_{n-1}^3}\sum_{k=1}^{(n-1)/2}q^{6((n-1)/2+k)^2}\frac{(q^{n+2};q^2)^3_{k-1}}{(q^{n+1};q^2)^3_{k}(-q^{n+1};q)^3_{2k}}\\
    &\quad\times\frac{(1+q^{n+2k})^3(1-q^{3n-2+6k})-q^{3n-2+6k}(1-q^{3n+6k})}{1-q}.
\end{align*}
Observe that the following elementary result has already been established in \cite{Guo-Euler},
\begin{align*}
    \frac{(q;q^2)_{(n-1)/2}}{(q^2;q^2)_{(n-1)/2}}\equiv (-1)^{(n-1)/2}q^{(n-1)^2/4}\pmod{\Phi_n(q)},
\end{align*}
and
\begin{align*}
    (-q^2;q)_{n-1}=\prod_{j=2}^{n}(1+q^j)\equiv 2\prod_{j=2}^{n-1}(1+q^j)\equiv \frac{2}{1+q}\pmod{\Phi_n(q)}.
\end{align*}
Using the fact that $q^n\equiv1 \pmod{\Phi_n(q)}$, we obtain
\begin{align*}
    S(n,q)\equiv &\frac{(-1)^{(n-1)/2}q^{9(n-1)^2/4}(1+q)^3[n]^3}{8}\\
    &\times\sum_{k=1}^{(n-1)/2}\frac{q^{6k(k-1)}((1+q^{2k})^3[6k-2]-q^{6k-2}[6k])}{[2k]^3{2k \brack k}_{q^2}^3}\pmod{\Phi_n(q)^4}.
\end{align*}
Combining the above congruence with \eqref{eq:k2-half-1}, we arrive at the desired congruence modulo $\Phi_n(q)^4$.
On the other hand, Theorem~\ref{thm:k2_divi} yields the desired
congruence modulo $[n]$.
The proof follows immediately from the fact that
\[
\operatorname{lcm}\bigl([n],\Phi_n(q)^4\bigr)
=[n]\Phi_n(q)^3.
\]

\section{Concluding Remarks}
In Section~2, we constructed a $q$-WZ pair that appears to be particularly
effective for studying $q$-supercongruences related to Van Hamme's
(K.2) supercongruence. In the present work, however, we used this pair
only to establish certain divisibility results . It would be worthwhile
to investigate whether it can also be used to provide alternative
proofs of Theorems~\ref{thm:main-k2} and \ref{thm:main-k2-2}.

Furthermore, in view of \eqref{eq:Sun-HM} and Corollary~\ref{cor:sun-gen}, we are led to the
following conjecture.
\begin{conj}
    Let $p>3$ be a prime and $r$ be a positive integer. Then
\begin{align*}
    \sum_{k=0}^{p^r-1}(42k+5)\frac{(\tfrac{1}{2})^3_k}{64^kk!^3}\equiv (-1)^{(p^r-1)/2}5p^r-(-1)^{(p^{r-1}-1)/2}p^{r+2}E_{p-3}\pmod{p^{r+3}}.
\end{align*}
\end{conj}
In 2015, Swisher\cite{Swisher} proposed further conjectures concerning the twelve
supercongruences (A.2)--(L.2) formulated by Van Hamme. For instance,
the following conjecture, labelled (K.3), may be viewed as a
generalization of \eqref{eq:Van-k2}.
\begin{conj}[Swisher\cite{Swisher}]
    Let $p>5$ be a prime and $r$ be a positive integer. Then
    \begin{align*}
    \sum_{k=0}^{(p^r-1)/2}(42k+5)\frac{(\tfrac{1}{2})^3_k}{64^kk!^3}\equiv (-1)^{(p-1)/2}p\sum_{k=0}^{(p^{r-1}-1)/2}(42k+5)\frac{(\tfrac{1}{2})^3_k}{64^kk!^3}\pmod{p^{4r}}.
\end{align*}
\end{conj}
Motivated by the above discussion, we conclude with the following further conjecture.
\begin{conj}
    Let $p>3$ be a prime and $r$ be a positive integer. Then
    \begin{align*}
    \sum_{k=0}^{p^r-1}(42k+5)\frac{(\tfrac{1}{2})^3_k}{64^kk!^3}\equiv (-1)^{(p-1)/2}p\sum_{k=0}^{p^{r-1}-1}(42k+5)\frac{(\tfrac{1}{2})^3_k}{64^kk!^3}-p^{3r}E_{p-3}\pmod{p^{3r+1}}.
    \end{align*}    
\end{conj}

\vskip 5mm\noindent{\bf  Declaration of competing interest.} There is no competing interest.

\vskip 5mm \noindent{\bf Data Availability Statement.}
Data sharing is not applicable to this article as no datasets were generated or analysed during the current study.

\vskip 5mm \noindent{\bf Acknowledgments.} This work was partially supported by the National Natural Science Foundation of China (Nos. 12401435 and 12461060).

\end{document}